\documentclass[11pt]{article}
\usepackage{amsmath, amssymb, amsthm}
\usepackage{geometry}
\usepackage{url, hyperref}
\usepackage[utf8]{inputenc}
\usepackage[french, english]{babel}
\usepackage{comment}

\newtheorem{THEOREM}{Theorem}[section]

\newtheorem{theorem}[THEOREM]{Theorem}
\newtheorem{lemma}[THEOREM]{Lemma}
\theoremstyle{definition}
\newtheorem{definition}[THEOREM]{Definition}
\newtheorem{claim}[THEOREM]{Claim}
\newtheorem{corollary}[THEOREM]{Corollary}
\newtheorem{example}[THEOREM]{Example}

\newtheorem{remark}[THEOREM]{Remark}
\newtheorem{Observation}[THEOREM]{Observation}
\newenvironment{observation}{\begin{Observation}}
{\end{Observation}}
\newtheorem{Notation}[THEOREM]{Notation}
\newenvironment{notation}{\begin{Notation}}
{\end{Notation}}

\newcommand{\forces}{\Vdash}
\newcommand{\dom}{\text{dom}}

\newcommand{\supt}{\text{supt}}

\newcommand{\ran}{\text{ran}}

\newcommand{\M}{\mathbf M}

\newcount\skewfactor
\def\mathunderaccent#1#2 {\let\theaccent#1\skewfactor#2
\mathpalette\putaccentunder}
\def\putaccentunder#1#2{\oalign{$#1#2$\crcr\hidewidth
\vbox to.2ex{\hbox{$#1\skew\skewfactor\theaccent{}$}\vss}\hidewidth}}
\def\name{\mathunderaccent\tilde-3 }

\newcommand{\rest}{\upharpoonright}

\newcommand{\cf}{\text{cf}}
\newcommand{\otp}{\text{otp}}
\newcommand{\eop}{\bigstar}
\newcommand{\DD}{\mathcal D}

\newcommand{\FF}{\mathcal F}
\newcommand{\HH}{\mathcal H}
\newcommand{\PP}{\mathcal P}

\newcommand{\eod}{\scriptstyle\blacksquare}

\title{Friedman-Gitman's $\kappa$-Perfect Set Forcing for Regular and Singular Cardinals}

\author{Mirna D{\v z}amonja\\
Logique Consult, Liège, Belgium}

\date{}

\begin{document}

\maketitle

\begin{abstract} S.D.-Friedman and Victoria Gitman \cite{FriedmanGitman:ModelOfACNotDCInaccessible} introduced a version of Perfect Set Forcing for 
$\kappa$ inaccessible and called it $\kappa$-Perfect Set Forcing. We show that the same forcing makes sense for any $\kappa$ satisfying 
$\kappa=\kappa^{<\kappa}$ and that it can be iterated with supports of size $\le\kappa$ while preserving all cardinals up to and including $\kappa^+$.

Motivated by a recent renewed interest in an old unsolved problem which has to do with adding an unbounded subset to a singular cardinal, we also explore a version of $\kappa$-Perfect Set Forcing for $\kappa$ a singular cardinal. If $\theta=\cf(\kappa)$, then the forcing with $\kappa$-Perfect Set Forcing preserves
cardinals up to and including $\theta$ and  adds an unbounded subset of order type $\theta$ to $\kappa$. Under GCH, it does not collapse $\kappa^+$ to 
$\theta$ and it preserves all the cardinals from $\kappa^{++}$ and above.
However, $\kappa$ has no reason to remain a cardinal in this extension. 

The function $f:\,\theta\to\kappa$ added by $\kappa$-Perfect Set Forcing  dominates on an unbounded subset of $\cf(\kappa)$ any function $g:\,\cf(\kappa)\to\kappa$ from the ground model. In the case of an uncountable $\kappa$ satisfying $\kappa=\kappa^{<\kappa}$, the domination is on a club subset of $\kappa$.

\end{abstract}

\section{Introduction} Perfect Set Forcing consists of conditions that are perfect subtrees of ${}^{<\omega}2$. We commonly say that the {\em splitting} of the forcing conditions is in two values. It is one of the best-known forcing notions, with its history going back to Muchnik's solution of the Post problem in \cite{zbMATH03117565}. These ideas were turned into a forcing notion by Sacks, so the resulting forcing notion is also called Sacks forcing. Its well-known properties are that it adds a minimal real, that it is not ccc, but that it can be iterated with countable supports and still preserve $\aleph_1$. Iterating this forcing $\omega_2$ times with countable support over a model of CH, we obtain a model in which the cardinality of the continuum is $\aleph_2$ but all other common cardinal characteristics of the continuum are $\aleph_1$ (see \cite{GeshckeQuickert} for a survey and proofs of many of these properties). Another striking property, discovered by Kanovei in \cite{zbMATH01335192} where he introduced geometric iterations, is that the Perfect Set Forcing can be iterated along any partial order using countable supports and still preserve $\aleph_1$.

S.D.-Friedman and Victoria Gitman \cite{FriedmanGitman:ModelOfACNotDCInaccessible} introduced a version of $\kappa$-Perfect Set Forcing for $\kappa$ inaccessible and discussed possible difficulties with iterating it, even $\omega$-many times. \footnote{Previous to \cite{FriedmanGitman:ModelOfACNotDCInaccessible}, incorrect attempts to defining this poset had been published in various references.}

On the other hand, in \cite{Property-B} we introduced the Generalised Perfect Forcing for $\kappa$ satisfying $\kappa^{<\kappa}=\kappa$ with splittings of its conditions in a  $(<\kappa)$-complete filter. For appropriately chosen filters, this forcing notion can be iterated with supports of size $\le\kappa$ while preserving all cardinals up to and including
$\kappa^+$. At the time we did not consider the $\kappa$-Perfect Set Forcing. We do that in this paper.

We show that there is a natural $\kappa$-Perfect Set Forcing notion both for $\kappa$ satisfying $\kappa=\kappa^{<\kappa}$ (so regular) and for $\kappa$ singular. For $\kappa=\kappa^{<\kappa}$ we obtain a strongly $(<\kappa)$-closed forcing with a property from \cite{Property-B} called Mastering $\kappa$, 
which allows us to prove that the forcing preserves $\kappa^+$. We also obtain that the forcing fits the amalgamation iteration technique we introduced in 
\cite{Property-B}, so it can be iterated with supports of size $\le\kappa$ and preserve all cardinals up to and including $\kappa^+$. The forcing can even be iterated with supports of size $\le\kappa$ along any well-founded partial order, and still preserve all cardinals up to and including $\kappa^+$.

More unusual is the $\kappa$-Perfect Set Forcing for singular $\kappa$. The purpose of introducing it is not an iteration theorem. This forcing has the property that it adds a new cofinal sequence of length $\theta$ to a singular cardinal of cofinality $\theta$. The forcing
preserves all cardinals up to and including $\theta$ and under GCH it guarantees that $\kappa^+$ is not collapsed to $\theta$. Note that when $\kappa$ is singular, there is no longer a reason for this forcing to preserve any other cardinals except the ones we mentioned and the cardinals
above the size of the forcing. The latter is simply guaranteed by the chain condition. These facts are proved in Theorem \ref{th:tale}.

The interest in Theorem \ref{th:tale} has to do with the following, still unsolved problem, posed by Solovay in the 1960s:

{\bf Solovay's problem (SP)}: Find a forcing to add an unbounded sequence to a singular cardinal $\kappa$, while keeping its cofinality, not adding any bounded subsets to $\kappa$, and preserving $\kappa^+$.

Many authors have unsuccessfully claimed to have solved this problem (\cite{DobrinenHathawayPrikry2020},  \cite{zbMATH07903059} and \cite[\S 1.3]{GitikPrikrylike} in published work). We have also done so in an arxiv preprint \cite{SP} before noticing a mistake a few days later. The difficult part in all these approaches is to obtain that no bounded sequences are added to the singular cardinal. Kanovei \cite{Kanovei1973} managed to do so, but his forcing does not preserve $\kappa^+$. Gitik has claimed in an e-mail communication on 07 September 2026 that infinitely many measurable cardinals are needed for a possible solution of (SP), but we were not convinced by his explanation. \footnote{Our preprint \cite{SP} was known to the set-theoretic community for a few weeks, and Golshani wrote about it, before Golshani and Gitik published the preprint \cite{copy-paste}. There they introduce a forcing they call the ideal-tree forcing. This seems to be quite inspired by the unreferenced preprint \cite{SP} where a forcing we called Generalised Perfect Set Forcing for a singular $\kappa$ is considered. The authors claim to have solved the problem (SP) by complicating the ideas of \cite{SP} by using many measurable cardinals and interleaved collapses. However, in our opinion their preprint inherited the main mistake of \cite{SP}, which was in the attempted proof that no bounded subsets are added to $\kappa$.}

Once we know that bounded subsets are likely added to $\kappa$, there is no more reason to believe that cardinals below $\kappa$ are preserved
and that $\kappa$ itself remains a cardinal.
For all we know, even under GCH the forcing might collapse all the cardinals up to including $\kappa^+$ to $\theta$ (the chain condition will guarantee that the cardinals $\kappa^{++}$ and above are preserved). In Theorem \ref{th:tale} we show that this does not happen to $\kappa^+$, that is, $(\kappa^+)^{\M}$ is not collapsed to $\theta$. This statement does carry some weight since the same argument does not work for
the forcing from \cite{SP}, which is defined just like the $\kappa$-Perfect Set Forcing here, but the splittings are with respect to a certain sequence of filters $\bar{F}=\langle \FF_:\,i<\theta\rangle$. In that case, the fronts of the trees used as forcing conditions are too large to allow us to prove that $\kappa^+$ remains $>\theta$. See the proof of Lemma \ref{mastering-kappa-sing2}(3).

While Theorem \ref{th:tale} represents a very modest step as far as the problem (SP) is concerned, it is interesting from the point of view of what it actually means to preserve the cofinality or a cardinality of a cardinal. The commonly seen forcing notions preserve an initial segment of the cardinals and then the cardinals above their chain conditions. This is not the case here and that introduces some finer points in the argument.
  
The paper is organised as follows.
In \S\ref{sec:kappa-Perfect} we introduce the $\kappa$-Perfect Set Forcing for $\kappa=\kappa^{<\kappa}$ and show its generic and cardinal preservation
properties. In \S\ref{ref:iteratons} we show that it can be iterated with supports $\le\kappa$ while preserving all cardinals up to and including $\kappa^+$. In \S\ref{sec:singular-Perfect} we prove Theorem \ref{th:tale} by defining the $\kappa$-Perfect Set Forcing for any singular cardinal and proving its relevant properties. 

\section{$\kappa$-Perfect Set Forcing for a regular $\kappa$}\label{sec:kappa-Perfect}
All our arguments, unless otherwise stated, take place in a fixed countable transitive model $\M$ of a string enough fragment ZFC${}^\ast$. See the Appendix of \cite{logic-of-forcing} for the background in the logic of forcing.

Let $\kappa$ be an infinite regular cardinal. We say that a subtree $p\subseteq {}^{{<\kappa}}2$ is  {\em $\kappa$-perfect} if 
\begin{itemize}
\item $\sup\{\dom(s):\,s\in p\}=\kappa$, 
\item for every $s\in p$, $| \{\alpha<\kappa:\,s\frown \alpha\in p\} | \in \{1,2\}$. If this cardinality is 2, we say that $s$ is splitting in $p$,
\item for any $s\in p$, there is
$t\supseteq s$ which is splitting.
\end{itemize}
For $s\in p$ we define its {\em splitting history} as
\[
{\rm deg}_p (s)=\{i < \dom(s):\,(\exists t\in p)\,[t\rest i =s\rest i \mbox{ and }t(i)\neq s(i)]\}.
\]

\begin{definition}\label{gSacks:def} (1) The $\kappa$-Perfect Tree forcing $\mathbb P=\mathbb P_\kappa$ is defined as follows:

The conditions in $\mathbb P$ are $\kappa$-perfect subtrees $p$ of ${}^{{<\kappa}}2$, satisfying the following additional conditions:
\begin{description}

\item [{\rm (a) [Closure of $p$]}] If $\delta<\kappa$ is a limit ordinal and $s\in {}^{\delta} 2$ is such that for all $\alpha<\delta$ we have $s\rest\alpha\in p$, then $s\in p$.
\item [{\rm (b) [Closure of splitting for every node]}] For every $s\in p$, the set ${\rm deg}_p (s)$ is a closed subset of $\dom(s)$.

Note that both (a) and (b) are vacuously true for $\kappa=\aleph_0$.

\end{description}
The order is defined by $p\le q$ if $p\supseteq q$.

The {\em stem} of $p$,
denoted by $s[p]$ is the unique splitting node of $p$ with ${\rm deg}_p (s)=\emptyset$.

Note that this is well-defined, since every node in an $\kappa$-perfect tree $p$ has a splitting extension and $\langle\rangle\in p$. So, there is a unique least splitting extension of the root, which is the stem.

\smallskip

{\noindent (2)} For $\zeta<\kappa$ the order $\le_\zeta$ is defined by letting 
$p\le_\zeta q$ if 
\begin{itemize}
\item $p\le q$,
\item for all $s\in p$ with ${\rm otp}({\rm deg}_p(s))< \zeta$ we have $s\in q$.
\end{itemize}

\smallskip

{\noindent (3)} For $p$ as above, we let $[p]$ be the set of $\kappa$-branches of $p$, namely
\[
[p]=\{f\in {}^\kappa 2:\,(\forall \alpha<\kappa) f\rest\alpha\in p\}.
\]
$\eod_{\mbox{\tiny{Def.}\ref{gSacks:def}}}$
\end{definition}

Note that for $\kappa=\aleph_0$ we get the Perfect Set Forcing. Since it is a well investigated forcing notion known to satisfy all the properties we shall discuss, from this moment on we shall concentrate on the case $\kappa>\aleph_0$. Keeping the notation from Definition \ref{gSacks:def}, we make several observations. 

\begin{observation}\label{obs:basicSacks} {\noindent (0)} If $p\supseteq q$ and $s\in q$, then ${\rm deg}_p (s)\supseteq {\rm deg}_q (s)$.
Each $\le_\zeta$ is a transitive relation.

[The second part of the first statement follows because $p\supseteq q$. If $p\le_\zeta q$ and $q\le_\zeta r$ then $p\supseteq q \supseteq r$ and hence $p\supseteq r$.
If $s\in p$ is such that ${\rm otp}({\rm deg}_p(s))< \zeta$, then $s\in q$ by the definition of $\le_\zeta$ and ${\rm otp}({\rm deg}_q(s))
\le  {\rm otp}({\rm deg}_p(s)) < \zeta$, hence $s\in r$.]

{\noindent (1)} $p\le_{\zeta+1} q$ implies that $q\cap {}^{\zeta} 2=p\cap {}^{\zeta} 2$.

[Since $q\subseteq p$, we clearly have $q\cap {}^{\zeta} 2\subseteq p\cap {}^{\zeta} 2$. For the other direction, suppose that $s\in p\cap {}^{\zeta} 2$. Then ${\rm deg}_p(s)\subseteq \dom(s)=\zeta$, hence ${\rm otp}({\rm deg}_p(s))\le \zeta<\zeta+1$.
So, if $p\le_{\zeta+1} q$, we have $s\in q$.]

{\noindent (2)} If $\zeta\le\xi$ and $p\le_\xi q$, then $p\le_\zeta q$. If $0<\delta<\kappa$ is a limit, then $\le_\delta=\bigcap_{\zeta<\delta}\le_\zeta$, and in fact
$\le_\delta=\bigcap_{\xi\le\zeta<\delta}\le_\zeta$ for any $\xi<\delta$.

[Follows from the definitions.]

{\noindent (3)} For $\delta$ limit $\in (0,\kappa)$, if $\langle p_\zeta:\,\zeta<\delta\rangle$ and $q$ are such that $p_\zeta\le_\zeta q$ for every 
 $\zeta<\delta$, then  $p_\zeta\le_\delta q$ for every $\zeta<\delta$.
 
 [Follows by (2).]
 
{\noindent (4)} If $f\in [p]$, then $C[f]=\{\alpha<\kappa:\,f\rest \alpha \mbox{ splits in }p\}$ is a club of $\kappa$.

[To see that $C[f]$ is unbounded, let $\alpha_0<\kappa$ be arbitrary and let $s=f\rest\alpha_0$, hence $s\in p$. Let $s\subseteq t$ for some $t$ such that
$t$ is splitting in $p$, where $t$ is the shortest such node. Hence $t\subseteq f$ and letting $\alpha=\dom(t)$ we obtain $\alpha_0\le\alpha$ and
$\alpha\in C[f]$. 

To see that $C[f]$ is closed, suppose that $\delta<\kappa$ is such that $\delta=\sup(C[f]\cap\delta)$ and let $s=f\rest(\delta+1)$. Then we have that 
$C[f]\cap\delta={\rm deg}_p (s)\cap\delta$, so by the closure of splitting of every node, we have that $\delta\in {\rm deg}_p(s)$. Hence $\delta\in C[f]$ as exemplified by $s\rest\delta$.]
\end{observation}

\begin{notation}\label{s-tree} Suppose that $p\in \mathbb P$ and $s\in p$. Let
\[
p_s=\{t\in p:\,t\subseteq s\vee s\subseteq t\}.
\]
Note that under these circumstances $p_s\in  \mathbb P$ and $p_s\ge p$.
\end{notation}

\begin{lemma}\label{lem:generic-kappa-function} Suppose that $G$ is a $\mathbb P$-generic filter. Then 
\[
g=\bigcup \{s[p]:\,p\in G\}
\]
is a function from $\kappa$ to $2$ and $g\in \mathbf M[G]\setminus \M$. 

In fact, for every $f\in {}^{\kappa} 2\cap \M$ the set $\{\alpha<\kappa:\,g(\alpha)\neq f(\alpha)\}$ is an unbounded subset of $\kappa$.
\end{lemma}

\begin{proof} Since $g$ is definable from $G$ and $\M[G]$ is a model of a sufficiently rich fragment of ZFC to guarantee that it contains all its definable elements, we have that $g\in \M[G]$. To show that $g$ is a function, suppose that $p,q\in G$. Hence there is $r\in G$ with $p,q\le r$ and in particular $s[r]\supseteq s[p], s[q]$.
Hence $s[p]$ and $s[q]$ are compatible as functions.

It follows from this and the definition of $\mathbb P_\kappa$ that $g$ is a function whose domain is some $\alpha\le\kappa$. To show that the domain is
actually $\kappa$ we need to demonstrate that for every $\alpha<\kappa$ the set $\DD_\alpha=\{q\in \mathbb P_\kappa:\,\dom(s[q])\ge\alpha\}$ is dense.
In fact, we shall prove the last statement of the lemma at the same time, by showing that moreover, for every $f\in {}^{\kappa} 2\cap \M$, the set
\[
\DD_{\alpha, f}=\{q\in \mathbb P_\kappa:\,\dom(s[q])>\alpha \mbox{ and }(\exists \beta\in \dom(s[q])\setminus \alpha)[s[q](\beta)\neq f(\beta)]\}
\]
is dense in $\mathbb P$.
Suppose that $p\in \mathbb P_\kappa$. By the definition of what a $\kappa$-perfect tree is, $p$ has a splitting node $s$ of height $>\alpha$. 
Let $t=s\frown l$ for $l\in 2\setminus\{ f(\dom(s))\}$. Then by
letting $q=p_t$ we obtain that $p\le q$ and $s[q]= t$. Therefore $q\in \DD_{\alpha, f}$.
$\eop_{\ref{lem:generic-kappa-function}}$
\end{proof}

\begin{notation}\label{genPrikrygeneric} The $g$ from $\kappa$ to $2$ as in Lemma \ref{lem:generic-kappa-function} is called {\em the generic function added by} $\mathbb P_\kappa$.
\end{notation}

\begin{lemma}\label{when-closed} (1) ${\mathbb P}_\kappa$ is $(<\kappa)$-closed and in fact every increasing sequence 
$\bar{p}=\langle p_\zeta:\,\zeta<\lambda\rangle$ for any $0<\lambda<\kappa$ has the least upper bound, namely $q=\bigcap_{\zeta<\lambda} p_\zeta$.

{\noindent (2)} Suppose that $\varepsilon <\kappa$ and $\bar{p}=\langle p_\zeta:\,\zeta<\lambda\rangle$ is in fact $\le_\varepsilon$-increasing. Then 
$q$ is also the least upper bound of $\bar{p}$ in the order $\le_\varepsilon$.
\end{lemma}

\begin{proof}  (1) Given $\lambda <\kappa$ and an increasing sequence $\bar{p}=\langle p_\zeta:\,\zeta<\lambda\rangle$ in $\mathbb P_\kappa$. 
Let $q=\bigcap_{\zeta<\lambda} p_\zeta$. Once we check that $q$ is a condition and an upper bound of $\bar{p}$, it will immediately follow that it is the lub. 

If $\lambda$ is a successor ordinal $\iota+1$, then the lemma is trivially true since then $q=p_\iota$. Hence, let us assume that $\lambda$ is a limit ordinal.
Clearly $\langle \rangle \in q$, so $q\neq \emptyset$ and clearly $q$ is downward closed since each $p_\zeta$ is.

\begin{claim}\label{cl:splitting extension} Every node in $q$ has a splitting extension.
\end{claim}

\begin{proof}[{\bf Proof of the Claim}] Let $s\in q$.
For $\zeta<\lambda$ let $t_\zeta\supseteq s$ be a splitting node in $p_\zeta$ with the least possible height.
Hence the sequence $\langle \dom(t_\zeta):\;\zeta<\lambda\rangle$ is non-decreasing.

Suppose first that this sequence stabilises, so there is $\zeta^\ast<\lambda$ such that for all $\zeta\in [\zeta^\ast, \lambda)$ we have that $t_\zeta$ is a fixed node
$t$. Then $t\in q$ and it is splitting in each $p_\zeta$, so it is splitting in $q$.

Otherwise, the sequence $\langle \dom(t_\zeta):\;\zeta<\lambda\rangle$ has a strictly increasing cofinal subsequence of length $\cf(\lambda)$. Let us denote that subsequence by $\langle o_\iota:\,\iota<\cf(\lambda)\rangle$ and let $r_\iota=p_\zeta$ for the least $\zeta$ such that $\dom(t_\zeta)=\dom(o_\iota)$. Note that in this case we
have $q=\bigcap_{\iota<\cf(\lambda)} r_\iota$ since $\langle r_\iota:\,\iota<\cf(\lambda)\rangle$ is $\le_{\mathbb P_\kappa}$-cofinal in $\langle p_\zeta:\,\zeta<\lambda\rangle$. Let
$t=\bigcup_{\zeta<\lambda} t_\zeta=\bigcup_{\iota<\cf(\lambda)} o_\iota$. Note that $\dom(t)<\kappa$ since $\lambda<\kappa$. Therefore by the closure property of each $r_\iota$ we have $t\in r_\iota$ for each 
$\iota$. Hence $t\in q$. Moreover,
by the closure of splitting for every node in every $r_\iota$, we have that $t$ is splitting in every $r_\iota$, and hence in every $p_\zeta$. Therefore $t$ is
splitting in $q$.
$\eop_{\ref{cl:splitting extension}}$
\end{proof}

\begin{claim}\label{cl:height} The height of $q$ is $\kappa$.
\end{claim}

\begin{proof}[{\bf Proof of the Claim}] First note that the situation of $\lambda$ being a successor ordinal $\zeta+1$ is clear, since then $q=p_{\zeta}$. So, without
loss of generality $\lambda$ is a limit ordinal $>0$.

Suppose for a contradiction that the claim is false, so let $\alpha<\kappa$ be the first ordinal $<\kappa$ such that $q$ has no nodes of level $\alpha$. We have $\alpha>0$ since $\langle\rangle \in q$.

If $\alpha$ is a limit ordinal, let $\langle s_i:\,i<\alpha\rangle$ be an increasing sequence of nodes of $q$ with $\sup({\rm ht}(s_i))=\alpha$. The existence of
such a sequence follows from the fact that every node in $q$ has a splitting extension, as we have shown in Claim \ref{cl:splitting extension}.

Hence $s=\bigcup_{i<\kappa} s_i$ is a function with domain $\alpha$. By the requirement (a) on the closure of conditions in ${\mathbb P}_\kappa$, we have that for every
$\zeta<\lambda$ the function $s$ is an element of $p_\zeta$. Hence $s\in q$, a contradiction.

So we conclude that $\alpha=\beta+1$ for some ordinal $\beta<\kappa$. Let $s\in q$ be on the level $\beta$, so $s$ is maximal. Let $t$ be a splitting extension of $s$ which is in $q$, and whose existence we have shown in Claim \ref{cl:splitting extension}. By the choice of $\alpha$, it follows that $t=s$, so $s$ is splitting. This in particular means that $s\frown l \in q$ for $l<2$, and this is a contradiction with $s$ being a maximal element.
$\eop_{\ref{cl:height}}$
\end{proof}

\begin{claim}\label{closure-Fsplitting}
Suppose that $\delta<\kappa$ is a limit ordinal and that for $s\in {}^\delta\kappa$ we have
\[
\sup(\{\alpha<\delta: s\rest \alpha\in q  \mbox{ [respectively, $s\rest\alpha$ splits in }q]\})=\delta.
\]
Then $s\in q$ [respectively, $s$ is a splitting node in $q$].
\end{claim}

\begin{proof} Under the given assumptions, we have
\[
\sup(\{\alpha<\delta: s\rest \alpha\in p_\zeta \mbox{[respectively, $s\rest\alpha$ splits in }p_\zeta]\})=\delta,
\]
for every $\zeta<\lambda$. Hence $s\in p_\zeta$ [respectively $s$ splits in $p_\zeta$] for every $\zeta<\lambda$. By the definition of $q$, we conclude that $s\in q$ [respectively, $s$ splits in $q$], 
$\eop_{\ref{closure-Fsplitting}}$
\end{proof}

The claims prove part (1) of the lemma.

\smallskip 
{\noindent (2)} Since $q$ is the least upper bound of $\bar{p}$ in $\le$ and $\le_\varepsilon\subseteq \le$, if we prove that $q$ is a $\le_\varepsilon$-upper bound of $\bar{p}$, it will follow immediately that it is the least upper bound.

If $\lambda$ is a successor ordinal, the lemma follows since $q$ is the last element of 
$\bar{p}$ and $\le_\varepsilon$ is transitive.

Suppose that $\lambda$ is a limit ordinal and let $\zeta<\lambda$, we need to prove that $p_\zeta\le_{\varepsilon} q$. Let $s\in p_\zeta$
be such that ${\rm otp}(\deg_{p_\zeta}(s))<\varepsilon$. The assumption that $\bar{p}$ is $\le_{\varepsilon}$-increasing means that
$s\in p_\xi$ for any $\xi\in [\zeta, \lambda)$. Hence $s\in q$ and so $p_\xi\le_{\varepsilon} q$.
$\eop_{\ref{when-closed}}$
\end{proof}

\begin{lemma}[{\bf Fusion Lemma}]\label{Sacks:Fusion} Suppose that $0<\delta\le \kappa$ is a limit ordinal and $\bar{p}=\langle p_\zeta:\,\zeta<\delta\rangle$ is such that $p_\zeta\le_{\zeta}  p_{\zeta+1}$ for each $\zeta$, while for limit ordinals $0<\varepsilon <\delta$ we have $p_\varepsilon=\bigcap_{\zeta<\varepsilon} p_\zeta$.

Then $q=\bigcap_{\zeta<\delta} p_\zeta$ is a condition such that for every $\zeta<\delta$ we have $p_\zeta\le_\zeta q$. Moreover, it is the least condition with that property.
\end{lemma}

\begin{proof} Let us first consider the situation $0<\delta<\kappa$. We shall prove that for any $\zeta\le\delta$ we have $p_\zeta\le_\delta p_\delta$.

Lemma \ref{when-closed}(2) implies that $q$ is a condition which is the least upper bound of $\bar{p}$ in any of the orders $\le_\varepsilon$ for $\varepsilon<\delta$. 
Hence for any fixed ordinal  $\zeta<\delta$, it follows that $p_\zeta\le_\varepsilon q$ for any $\varepsilon <\delta$. Since $\le_\delta=\bigcap_{\varepsilon <\delta}\le_\varepsilon$, we have  $p_\zeta\le_\delta q$. Hence $q$ is a common $\le_\delta$-upper bound of $\bar{p}$ and since by Lemma
\ref{when-closed}(1) it is the least upper bound in $\le$, then it is also the least upper bound in $\le_\delta$.

Now let us assume $\delta=\kappa$.

Clearly $q$ is subtree of ${}^{{<\kappa}} 2$ and $q\subseteq p_\zeta$ for any $\zeta<\kappa$. It is also clear that if $q$ satisfies the properties required, it is the least condition with these properties, in the sense that if $r$ has the same properties then $q\le r$. So let us concentrate on showing the required properties of $q$.

Suppose that $\zeta<\kappa$ and $s\in p_\zeta$ satisfies ${\rm otp}({\rm deg}_{p_\zeta}(s))< \zeta$ while $\zeta\le\xi<\kappa$. By the transitivity of
the relation $\le\zeta$ and the fact that $\zeta<\xi\implies \le_\zeta\supseteq \le_{\xi}$, we have that $p_\zeta\le_\zeta p_\xi$. Therefore $s\in p_\xi$.
Since $\xi$ was arbitrary, we obtain $s\in q$. This shows $p_\zeta\le_\zeta q$.

This argument can be used to show the closure of splitting in $q$. Namely, let $s\in q$ and consider $\deg_q(s)$. Let $\zeta<\kappa$ be such that ${\rm otp}(\deg_q(s))<\zeta$. Then for every $t\subseteq s$ we have $t\in p_\zeta$ and ${\rm otp}(\deg_{p_\zeta}(t))<\zeta$. In particular, $\deg_q(s)$ is the
same set as $\deg_{p_\zeta}(s)$, which we know is a closed subset of $\dom(s)$.

The above argument also shows that the height of $q$ is $\kappa$ since we can construct by induction on $\zeta$ an increasing sequence of functions 
$\langle s_\zeta:\,\zeta<\kappa\rangle$ such that $s_\zeta\in p_{\zeta+1}$ and ${\rm otp}({\rm deg}_{p_{\zeta+1}}(s_\zeta))=\zeta$. The existence of
such $s_\zeta$ follows by the fact that $p_{\zeta+1}$ is $\kappa$-perfect.
By the above, each $s_\zeta\in q$ and since ${\dom}(s_\zeta)\ge \zeta$, we have that the height of $q$ is at least $\kappa$. Of course, it 
cannot be greater than $\kappa$, so it is $\kappa$.

The closure of $q$ follows by definition, since if $s\in {}^{\delta} 2$ and $0<\delta<\kappa$ is a limit ordinal such that 
$\sup\{\alpha<\delta:\,s\rest\alpha\in q\}=\delta$, then for every $\zeta<\kappa$ we have $\sup\{\alpha<\delta:\,s\rest\alpha\in p_\zeta\}=\delta$ and
hence $s\in p_\zeta$ for all $\zeta$. Therefore $s\in q$. 

There remains one requirement to prove for $q$ to be $\kappa$-perfect, so let $s\in q$ and let us show that $s$ has a splitting extension in $q$.
Let $\alpha={\rm otp(deg}_q(s))$. Note that $\zeta\le\xi<\kappa\implies p_\zeta\supseteq p_\xi$ and hence ${\rm deg}_{p_\zeta}(s) \supseteq {\rm deg}_{p_\xi}(s)$, so
${\rm otp(deg}_{p_\zeta}(s))\ge {\rm otp(deg}_{p_\xi}(s))$.
Since then
$\langle {\rm otp(deg}_{p_\zeta}(s)):\,\zeta<\kappa \rangle$ is a decreasing sequence of ordinals, it must stabilise, so there is $\zeta^\ast$ such that for all $\zeta\in [\zeta^\ast,\kappa)$ we have
${\rm otp(deg}_q(s))=\alpha$. Without loss of generality, $\zeta^\ast>\alpha+1$. Let $t\supseteq s$, $t\in p_{\zeta^\ast}$ and $t$ is a splitting node
in $p_{\zeta^\ast}$ with no splitting nodes between $s$ and $t$. Hence ${\rm otp(deg}_{p_{\zeta^\ast}}(t))=\alpha$ and for any $i$ such that $t\frown i
\in p_{\zeta^\ast}$, we have
 ${\rm otp(deg}_{p_{\zeta^\ast}}(t\frown i))=\alpha+1< \zeta^\ast$. Therefore $t\in q$ is an splitting node and above $s$.
 
These observations finish the proof of the lemma.
$\eop_{\ref{Sacks:Fusion}}$
\end{proof}

\begin{remark}\label{rem:strong-mastering} In \cite[Def. 3.1]{Property-B} we introduced a property called Mastering $\kappa$.
It is a weaker version of Lemma \ref{mastering-kappa-def}(1) below, where the set $X$ is allowed to have size $\kappa$. In particular, Lemma 
\ref{mastering-kappa-def}(1) implies that under the assumption $2^{<\kappa}=\kappa$ and $\kappa$ regular, the forcing 
$\mathbb P_\kappa$ satisfies Mastering $\kappa$ from  \cite[Def. 3.1]{Property-B}. This remark will be used in Corollary \ref{Miller-propertyB} and in \S\ref{ref:iteratons}.
\end{remark}

\begin{lemma}\label{mastering-kappa-def} Under the assumption $2^{<\kappa}=\kappa$, the following conditions hold:

(1) Suppose that $\zeta<\kappa$ and $p\forces``\name{\tau}\mbox{ is an ordinal}"$.
Then there is $r\ge_{\zeta+1} p$ and a set $X$ of size $<\kappa$ such that $r\forces``\name{\tau}\in X"$.
\smallskip 

{\noindent (2)} Forcing with $\mathbb P_{\kappa}$ preserves $\kappa^+$.
\end{lemma}

\begin{proof} (1) Suppose that $\zeta<\kappa$ and $p\forces``\name{\tau}\mbox{ is an ordinal}"$.
Let $\{s_\alpha:\,\alpha\le \alpha^\ast\}$ be an enumeration of all $s\in p$ with ${\rm otp}(\deg_p (s))=\zeta$ and such that $s$ is a splitting node in $p$.

\begin{claim}\label{narrow-fronts}
$\alpha^\ast\le 2^{|\zeta|}$. 
\end{claim}

\begin{proof}[Proof of the Claim]
To see this, let us define some auxiliary objects.
For each $\alpha$ and $\iota<\zeta$ let $\beta^\alpha_\iota$ be such that $s\rest \beta^\alpha_\iota$ is a splitting node in $p$ and
${\rm otp}(\deg_p (s_\alpha \rest  \beta^\alpha_\iota ))=\iota$. This is well-defined by the assumption that ${\rm otp}(\deg_p (s))=\zeta$.
For each $\alpha<\alpha^\ast$ let $t_\alpha$ be the function from $\zeta$ to 2 defined by $t_\alpha(\iota)=i$ if $s (\beta^\alpha_\iota)=i$. 

Now it suffices to show that $\alpha\neq \alpha'\implies t_\alpha\neq t_{\alpha'}$ for $\alpha,\alpha'<\alpha^\ast$. Since $\alpha\neq \alpha'$ we have
$s_\alpha\neq s_\alpha'$. Note that by the assumption that $s_\alpha$ and $s_\alpha'$ are splitting, different from each other and both have the same order type of the set of the splitting nodes below them, we cannot have $s_\alpha \subseteq s_{\alpha'}$ or vice versa.
Hence $s_\alpha$ and $s_{\alpha'}$ are incompatible in $p$ and therefore there is the least $\beta$ such that $s_\alpha(\beta)\neq s_\alpha'(\beta)$
and both are defined. Hence $s_\alpha\rest\beta$ is a splitting node of $s_\alpha$ and so $\beta=\beta^\alpha_\iota$ for some $\iota<\zeta$,
where 
\[
\iota={\rm otp}(\deg_p (s_\alpha\rest  \beta^\alpha_\iota ))={\rm otp}(\deg_p (s_{\alpha'}\rest  \beta^\alpha_\iota )).
\]
We conclude that $\beta=\beta^{\alpha'}_\iota$ and hence $t_\alpha(\iota)=s_\alpha(\beta)\neq s_{\alpha'}(\beta)=t_{\alpha'}(\iota)$. 
$\eop_{\ref{narrow-fronts}}$
\end{proof}

By the assumption 
$2^{<\kappa}=\kappa$ we conclude that $2^{|\zeta|}<\kappa$ and hence by Claim \ref {narrow-fronts} we have $\alpha^\ast<\kappa$.

Let us continue and construct an extension $r$ of $p$.
For each $\alpha$ and $l<2$ such that $s_\alpha\frown l\in p$, let $r_{\alpha, l}\ge p_{s_\alpha\frown l}$ be some condition that decides the value of $\name{\tau}$, say $\gamma_{\alpha, l}$. Let 
\[
X=\{\gamma_{\alpha, l}:\,\alpha<\alpha^\ast, l<2\},
\]
so $|X|<\kappa$.
Now let $r=\bigcup_{\alpha<\alpha^\ast, l<2} r_{\alpha, l}$. We claim that $r\in \mathbb P_\kappa$ and $r\ge_{\zeta+1} p$. For the former claim, let us note that the conditions $r_{\alpha, l}$ are pairwise disjoint above their stems, since they have different stems. 
Each is $\kappa$-perfect, so, their union $r$ is also 
$\kappa$-perfect. For the closure property, note that if $\delta>0$ is a limit ordinal, $t\in {}^{\delta} 2$ and $t\rest \beta \in r$ for all $\beta<\delta$, then $t$ is either contained in an $s_\alpha$, so $t\in r$, or $t$ strictly contains $s_\alpha\frown l$ for some $\alpha$ and $l$, and is hence an element of $r_{\alpha,l}$. The closure of splitting is proved in a similar way. So $r$ is a condition and $p\le r$.

For the latter claim, first note that 
the elements $t$ of $p$ satisfying ${\rm otp}(\deg_p (t))=\zeta+1$ and having the smallest height with that property are exactly of the form $s_\alpha\frown l$ for some $\alpha<\alpha^\ast$ and $l<2$ such that $s\frown l\in p$. That is, since $s$ is splitting and ${\rm otp}(\deg_p (s))=\zeta$, we have ${\rm otp}(\deg_p (s\frown l))=\zeta+1$. If $t$ has the stated property, by the minimality of its height, it must be of the form $s\frown l$ for some $s$ splitting with ${\rm otp}(\deg_p (s))=\zeta$, so $s=s_\alpha$ for some $\alpha$. By the choice of $r_{\alpha, l}$s, we have that each relevant $t$ is in some $r_{\alpha, l}$, so in $r$. All the other $o$ with ${\rm otp}(\deg_p (o))=\zeta+1$ are such that for some $t$ of the above form we have $t\subseteq o$ and there are no splittings in 
$p$ between $t$ and $o$. Hence if $t\in r_{\alpha, l}$, then $o\in r_{\alpha, l}$ as well and so $o\in r$. 

Now suppose that $q\ge r$
and $q$ decides the value of $\name{\tau}$. Then $q$ must be compatible with some $r_{\alpha, l}$ and hence the value decided by $q$ for $\name{\tau}$
must be one among the $\gamma_{\alpha, l}$'s. Therefore $r\forces``\name{\tau}\in X"$.

\smallskip 
{\noindent (2)} Suppose that $\name{f}$ is a $\mathbb P_\kappa$-name for a function from $\kappa\to\kappa^+$. By induction on $\zeta<\kappa$
we construct a sequence $\bar{p}=\langle p_\zeta:\,\zeta<\kappa\rangle$ of conditions such that 
\begin{itemize}
\item $p_0$ is any given condition,
\item $p_{\zeta+1}\ge p_\zeta$ and $p_\zeta$ decides that the value of $\name{f}(\zeta)$ is in some set $X_\zeta\in \M$ of size $<\kappa$,
\item $p_\zeta=\bigcap_{\xi<\zeta} p_\xi$ for $0<\zeta<\kappa$ limit.
\end{itemize}
The ability to do this induction is guaranteed by (1) and by Lemma \ref{when-closed} (1). At the end we let $q$ be the fusion of $\bar{p}$, guaranteed to exist by the Fusion Lemma \ref{Sacks:Fusion}. Then $q$ forces $\ran(\name{f})$ to be contained in the set $\bigcup_{\zeta<\kappa}X_\zeta$, which is a set of size
$\le\kappa$ in $\M$, so it has supremum of size $<\kappa^+$. Hence $\name{f}$ cannot be cofinal in $\kappa^+$ in $\M[G]$.
$\eop_{\ref{mastering-kappa-def}}$
\end{proof}

In view of the iteration theory that will be done in \S\ref{ref:iteratons}, we recall a notion from \cite[Def. 3.1]{Property-B}, which in terms
already introduced in this paper becomes:

\begin{definition}\label{def:propertyB}[{\em Property B$(\kappa)$}]
A forcing notion ${\mathbb P}=(P,\le)$ satisfies {\em Property B$(\kappa)$} if it satisfies (i)  Fusion and  (ii)
Mastering $\kappa$.
$\eod_{\mbox{\tiny{Def.}} \ref{def:propertyB}}$
\end{definition}

\begin{corollary}\label{Miller-propertyB} If $2^{<\kappa}=\kappa$, then the $\kappa$-Perfect Tree forcing satisfies
Property B$(\kappa)$.
\end{corollary}

\begin{proof}  We obtain {\em Fusion} by Lemma \ref{Sacks:Fusion} and {\em Mastering $\kappa$} by Remark \ref{rem:strong-mastering} and Lemma \ref{mastering-kappa-def}(1).
$\eop_{\ref{Miller-propertyB}}$
\end{proof}

\begin{notation}\label{not:amalgam} We name the construction used in the proof of Lemma \ref{mastering-kappa-def} . Given $p, \zeta$ and $\name{\tau}$ as in the
beginning of that proof, we shall refer to 
$\{s_\alpha:\,\alpha\le \alpha^\ast\}$ as the {\em $\zeta$-front} of $p$ and to any $r$ as constructed there as {\em an ($\zeta+1, \name{\tau}$)-amalgam of $p$}.
\end{notation}

To conclude, we summarise the cardinal preservation properties of $\mathbb P(\FF)$.

\begin{lemma}\label{Sacks:preservation} Forcing with $\mathbb P_\kappa$ preserves the following cardinalities and cofinalities:
\begin{enumerate}
\item $\le\kappa$,
\item $\kappa^+$ if $2^{<\kappa}=\kappa$,
\item $\ge\kappa^{++}$ if $2^{<\kappa}=\kappa$ and $2^\kappa=\kappa^+$.
\end{enumerate}
\end{lemma}

\begin{proof} For cardinalities and cofinalities $\le\kappa$, the conclusion follows by the $(<\kappa)$-closure of ${\mathbb P}_\kappa$ and the existence of lubs.

Suppose that $2^{<\kappa}=\kappa$. Then every condition in ${\mathbb P}({\mathcal F})$ is a subset of a fixed set ${}^{<\kappa}2$
whose size is $\kappa$. Therefore the size of ${\mathbb P}({\mathcal F})$ is $\le 2^\kappa$. If we assume $2^\kappa=\kappa^+$,
it follows that the forcing has $\kappa^{++}$-cc and so it preserves cardinals $\ge\kappa^{++}$.
$\eop_{\ref{Sacks:preservation}}$
\end{proof}

\section{Iterating $\kappa$-Perfect Set Forcing with $\le\kappa$-supports}\label{ref:iteratons} We keep the notation and conventions from \S\ref{sec:kappa-Perfect}, in particular we have $\kappa=\kappa^{<\kappa}$.

In \cite[Th. 6.12]{Property-B} we have proven a general iteration theorem with supports of size $\le\kappa$ 
for forcings that are strongly $(<\kappa)$-closed, have strong fusion, are B$-\kappa$-proper and their iteration has amalgamation. The conclusion of the theorem is that then the limit of the iteration is strongly $(<\kappa)$-closed and B$-\kappa$-proper, and hence preserves all cardinals and cofinalities up to
and including $\kappa^+$. In \cite{Kanovei-style} we have extended that result to iterations along well-founded partial orders.

We show that $\kappa$-Perfect Set Forcing satisfies these properties, and hence is iterable while preserving cardinals $\le\kappa^+$. The proofs are very similar as those for the $\PP(\FF^\ast)$ in \cite[\S 7]{Property-B}, so the reader familiar with that material can just check the statements. For completeness, we write a self-contained proof.

We recall the relevant definitions one by one and check that $\kappa$-Perfect Set Forcing satisfies them.

\begin{definition}\label{def:strongclosure} A {\em strongly $(<\kappa)$-closed forcing notion} is a pair $({\mathbb P},F)$ where ${\mathbb P}$
is a forcing and
$F$ is a function which acts on increasing sequences of length $<\kappa$ of conditions in ${\mathbb P}$, so that for every 
such sequence $\bar{p}=\langle p_i:\,i<i^\ast\rangle$ where $i^\ast<\kappa$ we have that $F(\bar{p})$ is a common upper bound to $\bar{p}$.
$\eod_{\mbox{\tiny{Def.}} \ref{def:strongclosure}}$
\end{definition}

\begin{observation}\label{ex-strongclosure}
Lemma \ref{when-closed}(1) proved that the $\kappa$-Perfect Set Forcing ${\mathbb P}_\kappa$ is strongly 
$(<\kappa)$-closed, where for the value of the function $F$ applied to an increasing sequence $\langle p_i:\,i< i^\ast\rangle$ for $i^\ast<\kappa$  we take the intersection
$\bigcap_{i<i^\ast} p_i$.
\end{observation}

\begin{definition}\label{def:strongfusion} We say that a forcing notion ${\mathbb P}$ together with a sequence
$\langle \le_\zeta:\,\zeta<\kappa\rangle$ of orders witnessing fusion satisfies {\em strong fusion}, if there is a function 
$t:\,{}^{\le \kappa} {\mathbb P}\to {\mathbb P}$
with the properties described below.

For any $\delta\le \kappa$ a limit ordinal, $\zeta^\ast<\delta$ and a sequence $\langle p_\zeta:\,\zeta\in [\zeta^\ast, \delta)\rangle$ such that:
\begin{itemize}
\item $p_\zeta \le_\zeta p_{\zeta+1}$ for all $\zeta \in [\zeta^\ast, \delta)$,
\item for any $\varepsilon\in [\zeta^\ast, \delta)$ a limit ordinal, the condition $p_\varepsilon$ is the value of $t(\langle p_\zeta:\,\zeta\in [\zeta^\ast, \varepsilon)\rangle)$,
\end{itemize}
the condition $t(\langle  p_\zeta:\,\zeta\in [\zeta^\ast, \delta)\rangle)$ is the fusion limit of $\langle p_\zeta:\,\zeta \in [\zeta^\ast, \delta)\rangle$.
$\eod_{\mbox{\tiny{Def.}} \ref{def:strongfusion}}$
\end{definition}

\begin{observation}\label{ex-strongfusion} Lemma \ref{Sacks:Fusion} shows that the forcing $\mathbb P_\kappa$ has strong fusion, where 
\[
t(\langle  p_\zeta:\,\zeta\in [\zeta^\ast, \delta)\rangle)=\bigcap_{\zeta\in [\zeta^\ast, \delta)} p_\zeta.
\]
\end{observation}

\begin{corollary}\label{cor:B-kappa-proper} $\mathbb P_\kappa$ is $B$-$\kappa$-proper.
\end{corollary}

\begin{proof} Using Corollary \ref{Miller-propertyB} and Observation \ref{ex-strongfusion}, the conclusion follows by \cite[Th. 6.7.]{Property-B}, in which it is proved that any forcing satisfying property $B(\kappa)$ with a strong fusion is
$B$-$\kappa$-proper.
$\eop_{\ref{cor:B-kappa-proper}}$
\end{proof}

It is not important for our purposes to define $B$-$\kappa$-properness, as we only need it to cite \cite[Th. 6.12]{Property-B}. To be able to do so, we need to
prove one more property, this time of the iteration of $\kappa$-Perfect Set Forcing.
We recall the definition of the amalgamation property of an iteration from \cite[Def. 6.8]{Property-B}.

\begin{definition}\label{def:amalgamation} An iteration of property $B(\kappa)$ forcing $\langle ({\mathbb P}_\alpha, \name{Q}_\alpha):\,\alpha<\alpha^*\rangle$ is said to have {\em amalgamation} if for every $\alpha<\alpha^\ast$, for every $C\in [\alpha]^{<\kappa}$, for every $\zeta<\kappa$, for every dense open set 
$\DD\subseteq {\mathbb P}_\alpha$ and every $p\in {\mathbb P}_\alpha$, there is $q$ such that:
\begin{itemize}
\item $q\in \DD$,
\item $q\ge p$,
\item for every $\beta\in C$, we have $q\rest\beta\forces_{\mathbb P_\beta}``q(\beta)\name{\ge}^{\name{Q}_\beta}_{\zeta}\, p(\beta)"$.
\end{itemize}
$\eod_{\mbox{\tiny{Def.}} \ref{def:amalgamation}}$
\end{definition}

\begin{remark}\label{dense-ordinal}
By a well known argument about dense sets (see \cite[Obs. 3.2(2)]{Property-B}), in Definition \ref{def:amalgamation} we may restrict attention to 
$\DD$ being a dense set of conditions deciding the value of 
$\name{\tau}$ for some name for an ordinal.
\end{remark}

\begin{theorem}\label{th:amlgamation} Suppose that $\kappa=\kappa^{<\kappa}$ and let $\mathbb P_\kappa$ stand for the $\kappa$-Perfect Set Forcing.
Then any iteration $\bar{P}=\langle {\mathbb P}_\alpha, \name{Q}_\alpha:\,\alpha<\alpha^\ast\rangle$ where $\forces_{{\mathbb P}_\alpha}``\name{Q}_\alpha=\name{\mathbb P}_\kappa"$, made
with supports of size $\le\kappa$ has amalgamation.
\end{theorem}

\begin{proof} Let $\bar{P}$ be an iteration as in the above and let ${\mathbb P}_{\alpha^\ast}$ be its limit. The proof is by induction on $\alpha^\ast$, the case
$\alpha^\ast=0$ being trivial. We shall work directly with 
$\alpha=\alpha^\ast$ for Definition \ref{def:amalgamation}. Let $C, \zeta, \DD$ and $p$ be as in the premises of Definition \ref{def:amalgamation}, in 
particular $\DD$ is the dense set of conditions deciding the value of 
$\name{\tau}$ for some ordinal.
By extending $p$ if necessary, we may assume that $C\subseteq \supt(p)$.

Let $\chi$ be a large enough regular cardinal so that all the objects mentioned in the theorem are elements of $\HH(\chi)$ and let $N\prec (\HH(\chi), \in ,\prec^\ast_\chi)$ satisfy 
$|N|=\kappa$ and $N^{<\kappa}\subseteq N$, while $p, C, \DD, \bar{{\mathbb P}} \in N$. Here $\prec^\ast_\chi$ is a fixed well-order of $\HH(\chi)$
It is possible to find such $N$ since $\kappa=\kappa^{<\kappa}$.
Notice that $\supt(p)\subseteq N$ and without loss of generality $\name{\tau}\in N$, choosing the $\prec^\ast_\chi$-first such name in
$\HH(\chi)$ and applying the elementarity.
We need to find a $q\ge p$, $q\ge_{C, \zeta} p$ and a set $X\in {\mathbf M}$ of size $\le\kappa$ with 
$q$ forcing $\name{\tau}$ to be in $X$. 

We consider the set of the representatives of the equivalence by forcing classes of all functions $f$ defined on $\supt(p)$ 
such that: for every $\beta\in \supt(p)\cap N$, it is forced by $p\rest\beta$
that there is $\name{s}$ in the $\zeta$-front of $p(\beta)$ and an extension $f(\beta)=\name{r}_s$ of $\name{s}_{p(\beta)}$ satisfying that for some condition
$r$ we have
\begin{itemize}
\item $r\ge p$,
\item $r\in \DD\cap N$ and
\item $(\forall \beta\in C)\,r\rest\beta\forces_{\mathbb P_\beta} {``}r(\beta)\ge f(\beta)"$.
\end{itemize}
For each such $f$ we choose a condition 
$r_f\in N$ witnessing the above conditions. We let $X$ be the set of all values forced to $\name{\tau}$ by any such $r_f$,
which gives us a set of size $\le\kappa$, since we have chosen $r_f\in N$ and $|N|=\kappa$. 

We let $q$ be the condition defined as follows: $\supt(q)=\supt(p)$ and for every $\zeta\in \supt(p)$ the value of 
$q(\beta)$ is forced by $q\rest \beta$ to be 
 the $\zeta+1$- amalgam of $\{r_f(\beta):\,f\in \FF\}$. We extend $q$ to a condition whose support is $N\cap \alpha^\ast$ so that the value
 of $q(\beta)$ for $\beta\in N\setminus \supt(p)$ is the $1$-amalgam of $\{r_f(\beta):\,f\in \FF\}$.
 
We claim that  $q\forces {``}\name{\tau}\in X"$. Indeed, suppose $r\ge q$ and $r$ forces a value to $\name{\tau}$. We have defined $q$ so that $r$ must be compatible with $r_f$ for some $f\in \FF$, since $r_f\in N$ implies $\supt(r_f)\subseteq \supt(q)$. Therefore the value forced to $\name{\tau}$ by $r$ is already in $X$.
$\eop_{\ref{th:amlgamation}, \ref{th:iterationPrikry} }$
\end{proof}

An immediate consequence of the above is the main theorem of this section:

\begin{theorem}\label{th:iterationPrikry} Suppose that $\kappa=\kappa^{<\kappa}$. Then the iteration with supports of size $\le\kappa$ of $\kappa$-Perfect Set Forcing is strongly  $(<\kappa)$-closed and $B$-$\kappa$-proper. In particular, it preserves cardinals up to and including $\kappa^+$.
\end{theorem}

\begin{remark}\label{iter-well} In \cite{Kanovei-style} we have shown that with $\kappa$ as above, Generalised Perfect Set forcing can be iterated 
with supports of size $\le\kappa$  along any well-founded partial order and preserve cardinals $\le\kappa^+$. Using the same proof, the same is true for 
$\kappa$-Perfect Set Forcing. In \cite{zbMATH01335192} Kanovei proved that the ordinary Perfect Set Forcing can be iterated with countable supports along any partial order while preserving $\aleph_1$. 
\end{remark}

\section{$\kappa$-Perfect Set Forcing for $\kappa$ singular}\label{sec:singular-Perfect}
In this section we introduce a version of $\kappa$-Perfect Set Forcing $\mathbb P_\kappa$ for $\kappa$ singular and prove the following Theorem 
\ref{th:tale}.

\begin{theorem}\label{th:tale} Suppose that $\kappa$ is a singular strong limit cardinal of cofinality $\theta$ and $2^{<\theta}=\theta$. Then forcing with
$\mathbb P_\kappa$ has the following properties:
\begin{itemize}
\item it preserves the cardinals up to and including $\theta$ and makes $(\kappa^+)^{\M}$ have cofinality (so size) $>\theta$,
\item it adds a new cofinal sequence of length $\theta$ to $\kappa$,
\item either $\mathbb P_\kappa$ preserves $\kappa^+$, or there is a cardinal $\lambda\in (\theta, \kappa)$ such that all cardinals
in $[\lambda, \kappa^+]$ are collapsed to $\lambda$, and finally
\item if $2^\kappa=\kappa^+$, then $\mathbb P_\kappa$ preserves cardinals $\ge\kappa^{++}$.
\end{itemize}
\end{theorem}

The rest of this section is devoted to the proof of Theorem \ref{th:tale}.

\begin{proof}
We start with a model  $\M$ and a singular cardinal $\kappa$ with $\cf(\kappa)=\theta$ for some regular $\theta\ge\omega$. We also require
$2^{<\theta}=\theta$, which is automatically true if $\theta=\omega$, of course.

Let $\bar{\kappa}=\langle \kappa_i:\,i<\theta\rangle$ be an increasing continuous sequence of infinite cardinals with $\sup_{i<\theta}=\kappa$. 

\begin{definition}\label{Perfect-Singular}
We define the $\kappa$-Perfect Set Forcing $\mathbb P=\mathbb P_\kappa$  as in Definition \ref{gSacks:def}, but with an important modification:
\begin{equation}\label{limit-split}
(\forall p\in \mathbb P)(\forall s\in p)[s\mbox{ is splitting in }p\implies (\exists i<\theta)[\dom(s)=\kappa_i]].
\end{equation}
and we keep the rest of the notation of Definition \ref{gSacks:def}.

We reserve the notation $p,q,r$ and its derivatives for the elements of $\mathbb P$.
$\eod_{\mbox{\tiny{Def.}} \ref{Perfect-Singular}}$
\end{definition}

The following Observation \ref{obs:OK}(1) shows that there is no contradiction between the requirement (\ref{limit-split}) and the requirement of the closure of splitting of every node.

\begin{observation}\label{obs:OK} (1) If $p\in \mathbb P$, $s\in p$ and $\delta<\kappa$ is a limit ordinal such that $\sup({\rm deg}_p(s))=\delta$,
then $\delta$ is one of the cardinals $\kappa_i$.

{\noindent (2)} If $p\in \mathbb P$ and $s\in p$ then $\otp({\rm deg}_p(s))<\theta$.
\end{observation}

\begin{proof} (1) Equation (\ref{limit-split}) guarantees that ${\rm deg}_p(s)$ is a set of cardinals enumerated within $\bar{\kappa}$, hence it supremum $\delta<\kappa$ is also an element of $\bar{\kappa}$ since $\bar{\kappa}$ is continous.
Therefore $\delta$ was enumerated as some $\kappa_i$.

{\noindent (2)} By equation (\ref{limit-split}) we have ${\rm deg}_p(s)\subseteq \{\kappa_i:\,i<\theta\}$. On the other hand, since $\dom(s)\subset\kappa$
there must be some $i$ such that $\dom(s)\subset \kappa_i$. Letting $i^\ast$ be the first such $i$, we obtain 
\[
{\rm deg}_p(s)\subseteq \{\kappa_i:\,i<i^\ast\}
\]
and hence $\otp({\rm deg}_p(s))<i^\ast<\theta$.
$\eop_{\ref{obs:OK}}$
\end{proof}

By Observation \ref{obs:OK}(2), the only fronts in a $\kappa$-Perfect Tree are $\zeta$-fronts for some $\zeta<\theta$ and hence the only relevant relations for the case of $\kappa$-Perfect Trees are $\le_\zeta$ for $\zeta<\theta$.

The following Observation \ref{obs-basic-singular} is an adaptation of Observation \ref{obs:basicSacks} to our situation.

\begin{observation}\label{obs-basic-singular} {\noindent (0)} If $p\le q$ and $s\in q$, then ${\rm deg}_p (s)\supseteq {\rm deg}_q (s)$.
Each $\le_\zeta$ is a transitive relation.

[The same proof as that of Observation \ref{obs:basicSacks}(0).]

{\noindent (1)} $p\le_{\zeta+1} q$ implies that $q\cap {}^{\kappa_\zeta} 2=p\cap {}^{\kappa_\zeta} 2$.

[Since $q\subseteq p$, we clearly have $q\cap {}^{\kappa_\zeta} 2\subseteq p\cap {}^{\kappa_\zeta} 2$. For the other direction, suppose that $s\in p\cap {}^{\kappa_\zeta} 2$. Then ${\rm deg}_p(s)\subseteq \dom(s)\cap \{\kappa_i:\,i<\theta\}=\{\kappa_i:\,i<\zeta\}$, hence ${\rm otp}({\rm deg}_p(s))\le \zeta<\zeta+1$. So, if $p\le_{\zeta+1} q$, we have $s\in q$.]

{\noindent (2)} If $\zeta\le\xi$ and $p\le_\xi q$, then $p\le_\zeta q$. If $0<\delta<\theta$ is a limit, then $\le_\delta=\bigcap_{\zeta<\delta}\le_\zeta$, and in fact $\le_\delta=\bigcap_{\xi\le\zeta<\delta}\le_\zeta$ for any $\xi<\delta$.

[Follows from the definitions.]

{\noindent (3)} For $\delta$ limit $\in (0,\theta)$, if $\langle p_\zeta:\,\zeta<\delta\rangle$ and $q$ are such that $p_\zeta\le_\zeta q$ for every 
 $\zeta<\delta$, then  $p_\zeta\le_\delta q$ for every $\zeta<\delta$.
 
 [Follows by (2).]
 
{\noindent (4)} If $f\in [p]$, then $C[f]=\{i<\theta:\,f\rest \kappa_i \mbox{ splits in }p\}$ is a club of $\theta$.

[To see that $C[f]$ is unbounded, let $j<\theta$ be arbitrary and let $s=f\rest\kappa_j$, hence $s\in p$. Let $s\subseteq t$ for some $t$ such that
$t$ is splitting in $p$, where $t$ is the shortest such node. Hence $t\subseteq f$ and we obtain by equation (\ref{limit-split}) that 
$\dom(t)=\kappa_i$ for some $i\in [j, \theta)$, while
$i \in C[f]$ by the choice of $t$.

To see that $C[f]$ is closed, suppose that $\delta<\kappa$ is such that $\delta=\sup(C[f]\cap\delta)$ and let $s=f\rest(\delta+1)$. Then we have that 
$C[f]\cap\delta={\rm deg}_p (s)\cap\delta$, so by the closure of splitting of every node, we have that $\delta\in {\rm deg}_p(s)$. Hence $\delta\in C[f]$ as exemplified by $s\rest\delta$.]

\end{observation}

We keep the same notation from Notation \ref{s-tree}, and the same remark that $p_s\in \mathbb P$ still applies. Lemma \ref{lem:generic-kappa-function} adapted to our situation gives the following Lemma \ref{lem:generic-kappa-singular}.

\begin{lemma}\label{lem:generic-kappa-singular} Suppose that $G$ is a $\mathbb P$-generic filter. Then 
\[
g=\bigcup \{s[p]:\,p\in G\}
\]
is a function from $\kappa$ to $2$ and $g\in \mathbf M[G]\setminus \M$. 

In fact, for every $f\in {}^{\kappa} 2\cap \M$ the set $\{i<\theta:\,g(\kappa_i)\neq f(\kappa_i)\}$ is an unbounded subset of $\theta$.
\end{lemma}

\begin{proof} The proof is the same as that of Lemma \ref{lem:generic-kappa-function}, except that we note that any $\beta$ as constructed in the proof that 
$\DD_{\alpha, f}$ is dense is of the form $\kappa_i$ for some $i$, by equation (\ref{limit-split}).
$\eop_{\ref{lem:generic-kappa-singular}}$
\end{proof}

Let us keep the same notation as in Notation \ref{genPrikrygeneric} for the generic function $g$.

\begin{corollary}\label{cor-cofinal} The set $A$ whose characteristic function $h:\,\theta\to 2$ is given by $h(i)=g(\kappa_{i})$ for $i<\theta$, is cofinal in $\kappa$ and belongs to $\M[G]\setminus \M$.
\end{corollary}

\begin{proof} Since $h:\,\theta\to 2$, it is a characteristic function of some subset of $\theta$, hence $A$ is well-defined. As $h$ is definable from $g$ with parameters in $\M[G]$, we have as in the previous argument that $h,A\in \M[G]$. Setting $f:\,\kappa\to 2$ to be the constant-0 function, we have
that $f\in \M$, so we obtain by Lemma \ref{lem:generic-kappa-singular} that $\sup(\{i<\theta:\,g(i)=1\})=\theta$. This implies that 
$\sup(\{i<\theta:\,h(i)=1\})=\theta$ and hence $\sup(A)=\theta$. 

To see that $h\notin \M$, suppose the contrary and let $f:\,\kappa\to 2$ be defined by
\begin{equation*}
f(\alpha)=
\begin{cases}
h(i) &\mbox{if }\alpha=\kappa_{i}\\
0 &\mbox{otherwise}.
\end{cases}
\end{equation*}
Then $f\in \M$ but $\sup(\{i<\theta:\,g(\kappa_i)\neq f(\kappa_i)\})<\theta$, in contradiction with Lemma \ref{lem:generic-kappa-singular}.
$\eop_{\ref{cor-cofinal}}$
\end{proof}

We now turn to the closure argument from Lemma \ref{when-closed}, which adapted to our situation gives:

\begin{lemma}\label{when-closed-singular} (1) ${\mathbb P}$ is $(<\theta)$-closed and in fact every increasing sequence 
$\bar{p}=\langle p_\zeta:\,\zeta<\lambda\rangle$ for any $0<\lambda<\theta$ has the least upper bound, namely $q=\bigcap_{\zeta<\lambda} p_\zeta$.

{\noindent (2)} Suppose that $\varepsilon <\theta$ and $\bar{p}=\langle p_\zeta:\,\zeta<\lambda\rangle$ is in fact $\le_\varepsilon$-increasing. Then 
$q$ is also the least upper bound of $\bar{p}$ in the order $\le_\varepsilon$.
\end{lemma}

\begin{proof} The proof is very similar to the proof of Lemma \ref{when-closed}, but replacing $\kappa$ there by $\theta$. Since $\theta=\cf(\kappa)$,
we have that $\theta$ is a regular cardinal so the arguments of the proofs go through.
$\eop_{\ref{when-closed-singular}}$
\end{proof}

The Fusion Lemma \ref{Sacks:Fusion} also needs to be adapted for the fusion sequences of length $\theta$.

\begin{lemma}[{\bf Fusion Lemma}]\label{Sacks:Fusion-singular} Suppose that that $0<\delta\le\theta$ and
$\bar{p}=\langle p_\zeta:\,\zeta<\theta\rangle$ is such that
 $p_\zeta \le_{\zeta}  p_{\zeta+1}$ for each $\zeta<\delta$, while for limit ordinals $0<\varepsilon <\delta$ we have $p_\varepsilon=\bigcap_{\zeta<\varepsilon} p_\zeta$.

Then $q=\bigcap_{\zeta< \delta} p_\zeta$ is a condition such that for every $\zeta<\delta$ we have $p_\zeta\le_{\zeta} q$. Moreover, it is the least condition with that property.
\end{lemma}

\begin{proof} This is the same proof as the proof of Lemma \ref{Sacks:Fusion}.
$\eop_{\ref{Sacks:Fusion-singular}}$
\end{proof}

The following is the main point. It is for the part (3) that we had to pass from our previous idea of forcing with filter-many splittings, in \cite{SP}, to forcing with
$\kappa$-Perfect Forcing.

We note that  ``preserving the cofinalities" is often used imprecisely in the literature and this can lead to a wrong conclusion that a forcing that preserves the cofinality of a single cardinal preserves the fact that the cardinal is indeed a cardinal. This is obviously true for a regular cardinal, and it is true if all cofinalities are preserved globally (see \cite[VII, Lem 5.9]{Kunen}), but it is not true about a singular cardinal in general. For example, the cardinal 
$\aleph_\omega$ might become $\omega+\omega$ in the extension, so preserving its cofinality but no longer being a cardinal. 

\begin{lemma}\label{mastering-kappa-sing2} (1) Suppose that $\zeta<\theta$ and $p\forces``\name{\tau}\mbox{ is an ordinal}"$.
Then there is $r\ge_{\zeta+1} p$ and a set of ordinals $X$ of size $<\kappa$ such that $r\forces``\name{\tau}\in X"$.
\smallskip 

{\noindent (2)} Forcing with $\mathbb P$ preserves cardinals and cofinalities $\le\theta$. In particular $\theta$ remains a regular cardinal. The statement $\cf(\kappa)=\theta$ is still true in the extension.

{\noindent (3)} Forcing with $\mathbb P$ makes $(\cf(\kappa^+)^{\M})>\theta$ (hence $|(\kappa^+)^{\M}|>\theta$).

{\noindent (4)}  Either $(\kappa^+)^{\M[G]}=(\kappa^+)^\M$ or there is a cardinal $\lambda\in (\theta, \kappa^+]$ with $\cf(\lambda)>\theta$
such that after forcing with $\mathbb P$, $\lambda$ remains a cardinal and all cardinals in $[\lambda, \kappa^+]$ are collapsed to $\lambda$.

{\noindent (5)} Assuming GCH, $\mathbb P$ has the $\kappa^{++}$-chain condition, so it preserves all cardinals $\ge\kappa^{++}$.

\end{lemma}

\begin{proof} (1) We repeat the proof of Lemma \ref{mastering-kappa-def} and in particular obtain that the size of the $\zeta$-front of $p$
is $\le 2^{|\kappa_\zeta|}<\kappa$, as we have assumed that $\kappa$ is a strong limit. 

{\noindent (2)} Cardinals and cofinalities $\le\theta$ are preserved since the forcing is strongly $(<\theta)$-closed, by Lemma \ref{when-closed-singular}(1). In particular, $\theta$ remains regular. In Corollary \ref{cor-cofinal} we have shown that in $\M[G]$ there is a cofinal subset of $\kappa$ of order type 
$\theta$, hence $\cf^{\M[G]}(\kappa)\le\theta$.

Suppose for a contradiction that $\cf^{\M[G]}(\kappa)=\lambda < \theta$ and working in $\M[G]$, let $f:\,\lambda\to\kappa$ be a cofinal function exemplifying that.
Let $A=\{\alpha_i:\,i<\theta\}$ be the increasing enumeration of the set $A$ from Corollary \ref{cor-cofinal}. Define a function $h:\,\lambda\to \theta$
by
\[
h(\zeta)=\min\{\alpha_i:\,f(\zeta)<\alpha_i\},
\]
which is well defined since $\sup(A)=\kappa=\sup(\ran(f))$. We claim that $h$ is cofinal in $\theta$. Indeed, if $i<\theta$ then there is $\zeta<\lambda$
such that $f(\zeta)>\alpha_i$. This implies that $h(\zeta)>i$. So, $h$ is cofinal, which is in contradiction with $\theta$ being regular $>\lambda$.

{\noindent (3)} Suppose otherwise, so there is a cofinal function
$f:\,\theta\to(\kappa^+)^\M$ in $\M[G]$. Let us denote $\alpha=(\kappa^+)^\M$
and let $\name{f}$ be a $\mathbb P$-name for 
a cofinal function from $\theta$ to $\alpha$. 

Let $p_0\in \mathbb P$ any condition. By induction on $\zeta < \theta$ we construct a fusion sequence 
$\bar{p}=\langle p_\zeta:\,\zeta<\theta\rangle$ and a sequence $\langle X_\zeta:\,\zeta<\theta\rangle$ of sets of ordinals such that:
\begin{itemize}
\item $p_\zeta\le_{\zeta+1} p_{\zeta+1}$, 
\item $p_{\zeta+1}\forces ``\name{f}(\zeta)\in X_\zeta"$,
\item $|X_\zeta|<\kappa$,
\item $p_\delta=\bigcap_{\zeta<\delta} p_\zeta$ for $\delta\in (0,\theta)$ a limit ordinal.
\end{itemize}
The successor stages of this induction are assured by (1) and the limit ones by the Fusion Lemma \ref{Sacks:Fusion-singular}. By the same lemma we can 
find the fusion limit $q$ of $\bar{p}$. Let $X=\bigcup_{\zeta<\theta} X_\zeta$. Then $X$ is a set of ordinals, $X\in\M$ and $|X|\le\kappa$. By the construction we have that $q\forces``\sup(\ran(\name{f}))\le \sup (X\cap \alpha)"$. But $\sup(X\cap\alpha)<\alpha$ since $\alpha=\kappa^+$ is regular in $\M$. A contradiction. 

This shows that $(\cf(\kappa^+)^{\M})>\theta$ holds in $\M[G]$. The remark in the parentheses follows trivially.
\smallskip

{\noindent (4)} If $|\kappa^+|^{\M[G]}=|\kappa^+|^{\M}$, we are done.

Otherwise, consider the possible values of $\lambda=|(\kappa^+)^\M|^{\M[G]}$. Since $\lambda$ is a cardinal in $\M[G]$, it is also 
a cardinal in $\M$. By (3) we have that $\lambda\ge\cf(\lambda)>\theta$ and by the assumption that $\lambda<\kappa^+$ we have
$\lambda\le\kappa$. By (2) we have $\lambda<\kappa$. Since $|\lambda|^{\M[G|}=|(\kappa^+)^\M|^{\M[G|}$ we conclude that 
$|\beta|^{\M[G]}=\lambda$ for any $\beta\in [\lambda, (\kappa^+)^{\M}]$, so in particular for all $\M$-cardinals in that interval. 

\smallskip

{\noindent (5)} 
A $\kappa$-Perfect Tree is a subset of $\bigcup_{\alpha<\kappa} {}^{\alpha} 2$ and GCH implies that $2^{<\kappa}=\kappa$. So, every condition in 
$\mathbb P$ has size $\le\kappa$ and is a subset of a fixed set of size $\kappa$. Therefore there are $\le 2^\kappa=\kappa^+$ conditions in $\mathbb P$
and hence $\mathbb P$ trivially has $\kappa^{++}$-cc.

$\eop_{\ref{mastering-kappa-sing2}}$
\end{proof}
This finishes the proof of Theorem \ref{th:tale}
$\eop_{\ref{th:tale}}$
\end{proof}

\begin{example} Suppose that $\kappa=\aleph_\omega$. Then (4) of Theorem \ref{th:tale} gives that either $\aleph_{\omega+1}$ is preserved, or there is $n\ge 1$ such that all
cardinals in $[\aleph_n, \aleph_{\omega+1}]$ are collapsed to $\aleph_n$.
\end{example}

\section*{Research Support Acknowledgements}  
The author used the AI product GROK by X-AI as a research assistant for rough historical facts, finding references and \LaTeX questions. All mathematical developments are due to the author unassisted by the AI. The author thanks the British Library in London, the Bibliothèque Nationale de France, l'Institut Henri Poincare in Paris, la Bibliothèque Royale de Brussels, Math-Net.Ru, Association for Symbolic Logic and the London Mathematical Society for the memberships, providing her access to the scientific resources necessary for her research. She especially thanks the Steklov Institute of Mathematics in Moscow for their support during her visit for the week of 16th November 2026.

The mathematical support of being able to discuss with Vladimir Kanovei on this and related subjects is priceless.

\bibliography{../bibliomaster}
\bibliographystyle{plainurl}

\end{document}